\documentclass[11pt,reqno]{amsart}
\usepackage[margin=1.15in]{geometry}
\usepackage{amsmath,amssymb,amsthm,mathtools}
\usepackage[colorlinks=true,linkcolor=blue!50!black,citecolor=green!40!black,urlcolor=blue!50!black]{hyperref}
\usepackage{xcolor}
\usepackage{cite}
\usepackage{tikz}
\usepackage{booktabs}
\usepackage{longtable}
\usepackage{array}
\newtheorem{theorem}{Theorem}[section]
\newtheorem{proposition}[theorem]{Proposition}
\newtheorem{corollary}[theorem]{Corollary}
\newtheorem{conjecture}[theorem]{Conjecture}
\newtheorem{maintheorem}{Theorem}

\newcommand{\W}{W}
\newcommand{\Z}{\mathbb{Z}}
\newcommand{\C}{\mathbb{C}}
\newcommand{\R}{\mathbb{R}}
\renewcommand{\doteq}{\mathrel{\dot{=}}}
\title[Alexander polynomials for weaving links...]{Alexander polynomials for weaving links \\ 
and proofs of Hoste, Fox and Takemura conjectures}
\author[Aditya Dwivedi]{Aditya Dwivedi$^a$}
\author[Pichai Ramadevi]{Pichai Ramadevi$^a$}
\author[Abhigyan Saha]{Abhigyan Saha$^b$}
\author[Piotr Su{\l}kowski]{Piotr Su{\l}kowski$^b$}

\makeatletter
\renewcommand{\@setauthors}{%
\begin{center}
\author@andify\authors\authors\\[4pt]
\footnotesize\itshape
$^a$Department of Physics, Indian Institute of Technology Bombay, Powai, Mumbai 400076, India\\
$^b$Faculty of Physics, University of Warsaw, Pasteura 5, 02-093 Warsaw, Poland
\end{center}}
\makeatother
\makeatletter
\renewcommand{\subsection}{\@startsection{subsection}{2}{\z@}%
{.5\linespacing\@plus.7\linespacing}{.25\linespacing}%
{\normalfont\bfseries}}
\makeatother
\begin{document}
\begin{abstract}
Weaving links $\W(p,q)$ include an  infinite family of alternating hyperbolic links. Unlike the well-known torus links, a closed form expression for the Alexander polynomial $\Delta_{\W(p,q)}(t)$ has so far been available notably for $\W(3,q)$ and $\W(4,q)$. In this paper, we obtain the Alexander polynomial for any weaving link $\W(p,q)$ using the reduced Burau representation of the braid group. Using this form we prove (i) the Hoste condition and that  the roots of $\Delta_{W(p,q)}(t)$ lie on the unit circle and/or in the interval $(3-2\sqrt2,\,3+2\sqrt2)$, (ii) Fox's trapezoidal conjecture for $\Delta_{W(p, q)}(t)$, and (iii) the Takemura conjecture for Conway polynomial $\nabla_{W(p,q)}(z)$  relating $\W(p,q)$ to $\W(q,p)$.
\end{abstract}
\maketitle
\tableofcontents
\clearpage
\section{Introduction}\label{sec:intro}
One of the fundamental problems in knot theory is to give a classification of knots and links. The most natural way to address this question is to associate an algebraic expression for each knot or link which remains unchanged under the isotopy moves called Reidemeister moves. The Alexander polynomial $\Delta_L(t)$ introduced in~\cite{Ale28} is the first polynomial invariant for every link $L$ which partially solves the classification problem. This polynomial can be obtained in three equivalent ways: (i) from a presentation of the fundamental group of the link complement~\cite{Fox54, CF63}, (ii) from a Seifert matrix $V$ of the link~\cite{Sei35, Lic97}, and (iii) from the Burau representation of the braid group~\cite{Bur35, Bir74}. In this paper, we will focus on the Burau representation approach to determine the polynomial form $\Delta_L(t)$ for a family of weaving links obtained from the closure of appropriate braids. Further, an explicit form of such Alexander polynomials enables us to prove a few conjectures concerning this class of links.

Using the normalisation for an unknot $U$ as $\Delta^c_{U}(t)=1$~\cite{Con70}, the Alexander polynomial $\Delta^c_L=\pm t^m\Delta_L,\,2m\in\Z$ for any oriented $L$ can be determined by the skein relation
\begin{equation}\label{eq:alexander-skein}
\Delta^c_{L_+}(t)-\Delta^c_{L_-}(t)=\big(t^{1/2}-t^{-1/2}\big)\,\Delta^c_{L_0}(t),
\end{equation}
where the subscripts in the links denote the following convention: focus on a particular positive over-crossing in $L_+$ and replace that crossing by an under-crossing to give $L_{-}$ and no crossing (oriented smoothing) to give $L_0$. Instead of writing the Alexander polynomial in variable $t^{1/2}$, there is an equivalent polynomial in variable \(z=t^{1/2}-t^{-1/2}\) known in the literature as the Conway polynomial~\cite{Con70, Kau81} \(\nabla_L(z)=\Delta^c_L\in\Z[z]\) with the following modification of the skein relation~\eqref{eq:alexander-skein}:
\begin{equation}
\nabla_{L_+}(z)-\nabla_{L_-}(z)=z\,\nabla_{L_0}(z).
\end{equation}
These two equivalent polynomials have several interesting mathematical properties for many knots and links~\cite{Cro59,Mur58,Hos85,LM12,HMV24,KP15}. In this work, we investigate these properties on a particular family of alternating links known as weaving links. %

In order to define the weaving links, recall that the braid group $B_p$ on $p$ strands is generated by $\sigma_1,\dots,\sigma_{p-1}$, where $\sigma_i$ denotes the positive crossing between the $i$-th and $(i+1)$-th strands, subject to the relations
\begin{equation}\label{eq:braid-relations}
\sigma_i\sigma_j=\sigma_j\sigma_i\quad\text{for }|i-j|\geq2,\qquad\sigma_i\sigma_{i+1}\sigma_i=\sigma_{i+1}\sigma_i\sigma_{i+1}\quad\text{for }1\le i\le p-2.
\end{equation}
By Alexander's theorem, every link is the closure $\widehat\gamma$ of some braid $\gamma$. For instance, the torus link $T(p,q)$ is the closure of $(\sigma_1\sigma_2\cdots\sigma_{p-1})^q$. For integers $p\geq2$ and $q\geq1$, the weaving link $\W(p,q)$ is defined as the closure
\begin{equation}\label{eq:Ap}
\W(p,q)=\widehat{A_p^{\,q}},\qquad A_p=\sigma_1\sigma_2^{-1}\sigma_3\sigma_4^{-1}\cdots\sigma_{p-1}^{(-1)^{p}}\in B_p.
\end{equation}
Weaving knots and links for some values of $p$ and $q$ are identified in  Table~\ref{tab:weaving}.
Weaving links have been studied in different contexts, as the \emph{Turk's head knots}~\cite{Fox61a, Ash44}, the \emph{rosette knots}~\cite{Kro64}, billiard knots~\cite{LO99} and quasitoric braids~\cite{Lam99}; we refer to~\cite{DS} for their history. The name \emph{weaving links} refers to the infinite alternating square weave~\cite{CKP16a, CKP16b}. For $p\geq3$ and $q\geq2$, these links are prime, fibred and hyperbolic~\cite{NY00, MR90, DS}.

\begin{table}[ht]
\centering
\renewcommand{\arraystretch}{1.3}
\begin{tabular}{lll}
\toprule
$W(p,q)$ \qquad & Knot or link \qquad  &  $\Delta_{W(p,q)}(t)$ \\
\midrule
$W(2,q)$ & $T(2,q)$ & $\dfrac{1-(-t)^q}{1+t}$ \\
$W(3,2)$ & $4_1$ & $t^2-3t+1$ \\
$W(3,3)$ & $6^3_2$ & $(t-1)^4$ \\
$W(3,4)$ & $8_{18}$ & $(t^2-t+1)^2(t^2-3t+1)$ \\
$W(3,5)$ & $10_{123}$ & $(t^4-3t^3+3t^2-3t+1)^2$ \\
$W(4,2)$ & $6^2_3$ & $(1-t)(t^2-4t+1)$ \\
$W(4,3)$ & $9_{40}$ & $(t^2-t+1)(t^2-3t+1)^2$ \\
$W(4,4)$ & $L12a_{2008}$ & $(1-t)^5(t^2+1)(t^2-4t+1)$ \\
$W(4,5)$ & $15a_{84903}$ & $(t^4-t^3+t^2-t+1)(t^4-5t^3+7t^2-5t+1)^2$ \\
$W(5,2)$ & $8_{12}$ & $t^4-7t^3+13t^2-7t+1$ \\
$W(5,3)$ & $12a_{1019}$ & $(t^4-5t^3+7t^2-5t+1)^2$ \\
$W(5,4)$ & $16a_{375396}$ & $(t^4-3t^3+3t^2-3t+1)^2(t^4-7t^3+13t^2-7t+1)$ \\
$W(5,5)$ & --- & $(t-1)^8(t^4-4t^3+t^2-4t+1)^2$ \\
\bottomrule
\end{tabular}
\caption{Identification of weaving knots and links $W(p,q)$ for various $p$ and $q$, and their  Alexander polynomials $\Delta_{W(p,q)}(t)$ following from (\ref{eq:thmAintro}). The link symbols in the second column are given up to a mirror image. The family $W(2,q)$ are torus links $T(2,q)$, $4_1$ is figure-eight knot, and $6^3_2$ are Borromean rings. There is no specific symbol denoting $W(5,5)$ link.}
\label{tab:weaving}
\end{table}

For the Alexander polynomial, a recursive matrix formula and the divisibility relation were obtained in~\cite{Tak18}. Further, closed form expressions for the three-strand family $\W(3,q)$ were derived in~\cite{AC24}, and the four-strand family was studied in~\cite{Sau26a, Sau26b}. However, a closed form expression for arbitrary $p$ and $q$ has not been made known there. In this work, we find such a closed form expression for any $\W(p,q)$. We present it in Theorem~\ref{thm:A}, see~\eqref{eq:thmA}, and it takes the form
\begin{equation}
\Delta_{\W(p,q)}(t)
=\Omega_q(t)^{\varepsilon_p}\prod_{j=1}^{b_p}\prod_{k=1}^{q-1}\Big[t^2-\Big(4\cos^2\frac{\pi j}{p}-2\cos\frac{2\pi k}{q}\Big)t+1\Big]\label{eq:thmAintro}
\end{equation}
where $b_p=\lfloor(p-1)/2\rfloor$, $\varepsilon_p=p-1-2b_p$, and $\Omega_q(t)=(1-(-t)^q)/(1+t)$. The explicit form of some of these polynomials is also given in Table \ref{tab:weaving}.

Furthermore, taking advantage of an explicit form of Alexander polynomials, we answer three natural questions about the Alexander and Conway polynomials of weaving links that were listed among the open problems for this family in~\cite[Section~6.4 and Problems~G and~H]{DS}. Two of them come from general conjectures about alternating knots, namely Fox's trapezoidal conjecture on the coefficients of the Alexander polynomial and Hoste's conjecture on its nonzero roots. Fox's conjecture has been established for several classes of alternating knots~\cite{Har79, Mur85, OS03alt, Jon09, HMV24, AJK24, MSV25}, but it remains open in general~\cite{Chb24}. On the other hand, Hoste's conjecture is known to fail for some alternating knots~\cite{HIS19}, so that it has to be checked family by family. For weaving knots, both conjectures have been verified for three strands~\cite{AC24}, and Fox's conjecture has recently been proved for four strands~\cite{Sau26a}. In this work we prove these conjectures for all weaving knots.

The third question concerns the relation between $\W(p,q)$ and $\W(q,p)$. Note that these are different links unless $q=1$ (both $U$) or $p=q$~\cite[Theorem~A]{DS}, so that a priori there is no reason for their invariants to be related. Interestingly, using skein relations, it was observed in~\cite{Tak16} that for $q\in\{2,3\}$ the coefficients of their Conway polynomials are related by a simple rule. For clarity, we state below the three conjectures, which are now theorems for the family.

\begin{conjecture}[Hoste, see~\cite{Sto05}]\label{conj:hoste}
For every alternating knot $K$, every root $z$ of $\Delta_K(t)$ satisfies $\operatorname{Re}z>-1$.
\end{conjecture}

\begin{conjecture}[Fox~\cite{Fox61b}]\label{conj:fox}
For every alternating knot $K$, the absolute coefficients $\alpha_i$ of $\Delta_K$ (span $2n$) form a trapezoidal sequence, that is, there is an integer $0\le n-r\le n$ such that
\begin{equation}\label{eq:trapezoid}
\alpha_0<\alpha_1<\cdots<\alpha_{n-r}=\cdots=\alpha_{n+r}>\cdots>\alpha_{2n-1}>\alpha_{2n}.
\end{equation}
Allow empty chains.
\end{conjecture}

\begin{conjecture}[Takemura~\cite{Tak16}]\label{conj:takemura}
Write $\nabla_{\W(p,q)}(z)=\sum_ra_rz^r$ and $\nabla_{\W(q,p)}(z)=\sum_rb_rz^r$. Then $b_r=a_r$ if $r\equiv0,1\pmod4$, and $b_r=-a_r$ if $r\equiv2,3\pmod4$.
\end{conjecture}
We prove the above three conjectures for $\W(p,q)$ using a concise form of Alexander polynomials for weaving links~\eqref{eq:thmAintro}.

The paper is organised as follows. Section~\ref{sec:prelim} provides the preliminaries on Burau representation for any braid generator. In Section~\ref{sec:alexander}, we focus on the derivation of the $\Delta_{\W(p,q)}(t)$ for weaving links and investigate its roots. Then we discuss Fox's conjecture in Section~\ref{sec:fox} and prove Takemura's conjecture in Section~\ref{sec:conway} for these weaving links. %
\bigskip
\section{Preliminaries}\label{sec:prelim}
By Alexander's theorem, every oriented link can be represented as the closure of a braid. We recall the Burau representation and its relation to the Alexander polynomial, and describe a choice of basis that will be useful in our study of weaving links. We conclude with the two-strand torus links as a simple example and $4_1$.
\subsection{The Burau representation}\label{subsec:burau} Let $B_p$ be the braid group on $p$ strands, with standard generators $\sigma_1,\ldots,\sigma_{p-1}$ satisfying the relations in~\eqref{eq:braid-relations}. The Burau representation~\cite{Bur35, Bir74} is a homomorphism
\begin{equation}
\rho:B_p\longrightarrow GL_p(\mathbb{Z}[t,t^{-1}]),
\end{equation}
which assigns to each generator $\sigma_i$ the identity matrix, except in rows and columns $i$ and $i+1$, where it has the block
\begin{equation}\label{eq:burau-block}
\begin{pmatrix}1-t&t\\1&0\end{pmatrix}.
\end{equation}
Since this block has determinant $-t$, the corresponding block for $\rho(\sigma_i^{-1})$ is
\begin{equation}\label{eq:burau-block-inverse}
\begin{pmatrix}0&1\\t^{-1}&1-t^{-1}\end{pmatrix}.
\end{equation}
Using the above Burau representations of the generators, we can determine the matrix form for any arbitrary braid word.

Notice that the entries in each row of the matrices $\rho(\sigma_i)$ and $\rho(\sigma_i^{-1})$ sum to $1$. It follows that the vector $v=(1,\ldots,1)^T$ remains invariant under the action of every generator and its inverse. In particular,
\begin{equation}\label{eq:v-fixed}
\rho(\gamma)v=v,\qquad\gamma\in B_p.
\end{equation}
Equivalently,
\begin{equation}
(I_p-\rho(\gamma))v=0.
\end{equation}
Since $v$ is nonzero, the matrix $I_p-\rho(\gamma)$ has a nontrivial kernel and is therefore singular. Hence
\begin{equation}\label{eq:det-vanishes}
\det(I_p-\rho(\gamma))=0
\end{equation}
for every $\gamma\in B_p$. In fact, the most general $t$ dependent fixed row vector,
\begin{equation}
w=w_1(1,t,\ldots,t^{p-1}),
\end{equation}
obeys
\begin{equation}
w\rho(\sigma_i)=w,\ \forall i\implies w\rho(\gamma)=w~~\forall\gamma\in B_p.
\end{equation}
Hence we must eliminate the contribution of $v$ via the $t$ dependent vector $w$ ($w_1=1$) to obtain a $(p-1)$-dimensional matrix family $\bar\rho$, referred to as the reduced Burau representation, obeying $\det(I_{p-1}-{\bar\rho}(\gamma))\neq0$ iff $\Delta_{\hat\gamma}\ne0$. We will discuss the explicit construction of the reduced Burau representation in the following subsection.
\subsection{The reduced Burau representation}\label{subsec:reduced}
There exists a convenient choice of basis which helps in determining the matrix form for ${\bar\rho}(\gamma)$.

Let $e_1,\ldots,e_p$ denote the standard basis vectors for the $p$-dimensional vector space $\C(t)^p$. We will work with the following $p-1$ vectors of an equivalent basis (with $v$) defined as
\begin{equation}
f_k=te_k-e_{k+1},\qquad1\leq k\leq n\ [n=(p-1)].
\end{equation}
Observe that $wf_k=0$ which implies that these $f_k$ vectors belong to $\ker w$ (basis by top minor $t^n$).

For any column vector $x=(x_1,\ldots,x_p)^T$, the action of a generator can be written directly from~\eqref{eq:burau-block} as
\begin{equation}\label{eq:direction}
\rho(\sigma_i)x=x+(x_{i+1}-x_i)f_i.
\end{equation}
Applying this identity to the basis vectors gives (in range)
\begin{equation}\label{eq:fk1}
\rho(\sigma_i)f_{i-1}=f_{i-1}+f_i~;~\rho(\sigma_i)f_i=-tf_i~;~\rho(\sigma_i)f_{i+1}=f_{i+1}+tf_i,
\end{equation}
while the remaining basis vectors are fixed. It will be useful to rescale this basis by setting
\begin{equation}\label{eq:hk}
h_k=t^{n-k}f_k,\qquad1\leq k\leq n.
\end{equation}
The relations~\eqref{eq:fk1} for this rescaled basis take the form
\begin{equation}\label{eq:h-action}
\rho(\sigma_i)h_{i-1}=h_{i-1}+th_i~;~\rho(\sigma_i)h_i=-th_i~;~\rho(\sigma_i)h_{i+1}=h_{i+1}+h_i~.
\end{equation}
In fact, as $wv\ne0$, the $p$-dimensional matrix form of $\rho(\gamma)$ can be brought to the following block diagonal form involving the reduced Burau matrix:
\begin{equation}\label{eq:reduced-burau}
[\rho(\gamma)]_{(h_k),v}=\begin{pmatrix}\bar\rho(\gamma)&0\\0&1\end{pmatrix},
\end{equation}
where the array of entries of $\bar\rho(\sigma_i)=S_i$ in the basis $h_1,\ldots,h_n$ obeying~\eqref{eq:h-action} turns out to be
\begin{equation}\label{eq:Si-def}
S_i=\text{the identity matrix with row }i\text{ replaced by }(\ldots,0,t,-t,1,0,\ldots),
\end{equation}
where $t,-t,1$ occur in columns $i-1,i,i+1$, respectively, whenever these columns exist.

Hence for two-strand braid, the reduced Burau matrix $S_1=(-t)$. For three strands, the matrix form of $S_1$ and $S_2$ will be
\begin{equation}\label{eq:S-examples}
S_1=\begin{pmatrix}-t&1\\0&1\end{pmatrix},\qquad S_2=\begin{pmatrix}1&0\\t&-t\end{pmatrix}.
\end{equation}
Similarly each of $S_1,S_2,S_3\in\bar\rho(B_4)$ is as follows:
\begin{equation}
\begin{aligned}S_1&=\begin{pmatrix}-t&1&0\\0&1&0\\0&0&1\end{pmatrix},&S_2&=\begin{pmatrix}1&0&0\\t&-t&1\\0&0&1\end{pmatrix},&S_3&=\begin{pmatrix}1&0&0\\0&1&0\\0&t&-t\end{pmatrix}.\end{aligned}
\end{equation}
Note that $\det S_i=-t$ and the matrix form of $S_i^{-1}$ also differs from the identity only in its $i$-th row, where the entries in columns $i-1,i,i+1$ are $1,-t^{-1},t^{-1}$, respectively. These reduced Burau representation matrices $S_i$ also obey the braid group relations~\eqref{eq:braid-relations}. We will now construct the Alexander polynomial for arbitrary braid word using the reduced Burau representation in the following subsection.
\subsection{The Alexander polynomial of a closed braid}\label{subsec:burau-alexander}
There is a concise classical formula~\cite[Theorem~3.11]{Bir74},~\cite[Section~3.4]{KT08} giving the Alexander polynomial for any knot or link obtained from closure of braids. If $\gamma\in B_p$ and $\widehat{\gamma}$ denotes its closure, then
\begin{equation}\label{eq:burau-closure}
\Delta_{\widehat{\gamma}}(t)\doteq\frac{1-t}{1-t^p}\det\bigl(I_{p-1}-\bar\rho(\gamma)\bigr),
\end{equation}
where $\doteq$ denotes equality up to multiplication by a unit $\pm t^k$ in $\mathbb Z[t,t^{-1}]$.

The simplest class of links called torus links $T(2,q)$ ($q>0$) can be obtained from the closure of two-strand braids with braid word $\sigma_1^q$. The reduced Burau matrix $S_1^q=(-t)^q$ which is 1-dimensional. Hence the Alexander polynomial for this family is
\begin{equation}\label{eq:T2q}
\Delta_{T(2,q)}(t)\doteq\frac{1-t}{1-t^2}\bigl(1-(-t)^q\bigr)=\Omega_q(t),
\end{equation}
where
\begin{equation}\label{eq:Omega}
\Omega_q(t)=\frac{1-(-t)^q}{1+t}=\sum_{k=0}^{q-1}(-t)^k.
\end{equation}
Our familiar trefoil corresponds to $q=3$ whose Alexander polynomial is $1-t+t^2$. For this $T(2,q)$ family, the roots of the Alexander polynomial are on the unit circle:
\begin{equation}
t_k=-e^{-2\pi ik/q},\qquad1\leq k\leq q-1,
\end{equation}
with the real part of these roots satisfying
\begin{equation}
\operatorname{Re}(t_k)=-\cos\left(\frac{2\pi k}{q}\right)>-1.
\end{equation}
The above results on the roots are consistent with Conjecture~\ref{conj:hoste}.

For a nontrivial higher strand braid, we will present another example $\gamma=g(4_1)=(\sigma_1\sigma_2^{-1})^2$ whose closure gives $4_1$ knot. Its unreduced Burau matrix is
\begin{equation}\label{eq:burau-example}
\rho(g(4_1))=\begin{pmatrix}(1-t)^2&1&-(1-t)^2\\1-t&0&t\\t^{-1}&t^{-1}-t^{-2}&(1-t^{-1})^2\end{pmatrix},
\end{equation}
and the corresponding reduced Burau matrix is
\begin{equation}\label{eq:reduced-example}
\begin{aligned}\bar\rho(g(4_1))=\bigl(S_1S_2^{-1}\bigr)^2=\begin{pmatrix}1-t&-t^{-1}\\1&-t^{-1}\end{pmatrix}^2&=\begin{pmatrix}(1-t)^2-t^{-1}&1-t^{-1}+t^{-2}\\1-t-t^{-1}&t^{-2}-t^{-1}\end{pmatrix}.\end{aligned}
\end{equation}
The determinant for $4_1$ knot turns out to be
\begin{equation}\label{eq:reduced-example-det}
\begin{aligned}\det\bigl(I_2-\bar\rho(\gamma)\bigr)&=-t^{-2}(1+t+t^2)(t^2-3t+1).\end{aligned}
\end{equation}
Since the closure of $\gamma$ is the $4_1$ knot,~\eqref{eq:burau-closure} gives
\begin{equation}
\begin{aligned}\Delta_{4_1}(t)&\doteq\frac{1-t}{1-t^3}\bigl(-t^{-2}\bigr)(1+t+t^2)(t^2-3t+1)\\&=-t^{-2}(t^2-3t+1)\doteq t^2-3t+1.\end{aligned}
\end{equation}
Unlike the roots of $T(2,q)$ family which are on the unit circle, we see that the $4_1$ Alexander polynomial $t^2-3t+1$ roots are real and positive:
\begin{equation}
t_\pm=\frac{3\pm\sqrt5}{2},\qquad t_+\approx2.618,\quad t_-\approx0.382,
\end{equation}
with their real parts satisfying
\begin{equation}
\operatorname{Re}(t_\pm)=t_\pm>0>-1.
\end{equation}
Thus the $4_1$ roots are consistent with Conjecture~\ref{conj:hoste}.

Our aim is to first determine the Alexander polynomial as a closed form expression for a most general family of weaving links which includes $T(2,q)$ and $4_1$. We discuss these details in the following section. Such a closed form is essential to validate the three conjectures mentioned in the introduction for this family of weaving links.
\bigskip
\section{Alexander polynomial of weaving links}\label{sec:alexander}
In this section, we obtain a closed form expression for the Alexander polynomial of $\W(p,q)$, using the reduced Burau representation of Section~\ref{sec:prelim}.

Recall that $\W(p,q)$ is the closure of $A_p^{\,q}$, where $A_p$ is the weaving braid~\eqref{eq:Ap}. Writing $n=p-1$, the reduced Burau matrix of $A_p$ in the basis of Section~\ref{subsec:reduced} is
\begin{equation}\label{eq:Mp}
M_p=\bar\rho(A_p)=S_1S_2^{-1}S_3S_4^{-1}\cdots S_n^{(-1)^{n+1}},
\end{equation}
which we will refer to as the \emph{weaving matrix}. By the Burau formula~\eqref{eq:burau-closure}, the Alexander polynomial of $\W(p,q)$ is then given by
\begin{equation}\label{eq:closure}
\Delta_{\W(p,q)}(t)\ \doteq\ \frac{1-t}{1-t^p}\,\det\big(I_n-M_p^{\,q}\big),
\end{equation}
where $I_n$ denotes the $n\times n$ identity matrix. In order to evaluate~\eqref{eq:closure}, we will first determine the characteristic polynomial $\chi_p(\lambda)=\det(\lambda I_n-M_p)$ of the weaving matrix when $q=1$. Note that the characteristic polynomial remains the same under conjugation. Exploiting this conjugation property and the braiding relations~\eqref{eq:braid-relations}, we can always bring $M_p$ to the following form:
\begin{equation}\label{eq:conjugation}
M_p\xrightarrow{{\rm conjugation}~C_p}C_pM_pC_p^{-1}=\underbrace{(S_1S_3S_5\ldots)}_U\underbrace{(S_2^{-1}S_4^{-1}\ldots)}_{V^{-1}},
\end{equation}
where $C_p$ involves products of the braiding generators $S_i$ and $S_i^{-1}$ (multiply $M_p$'s suffixes from $\dots,S_5,S_3$). For example, $S_3M_4S_3^{-1}=(S_1S_3)S_2^{-1}$. Hence, the characteristic polynomial can be written involving $U,V^{-1}$ as follows:
\begin{equation}\label{eq:similarity-char}
\chi_p(\lambda)=\det(\lambda I_n-M_p)=\det\big(C_p(\lambda I_n-M_p)C_p^{-1}\big)=\det(\lambda I_n-UV^{-1}).
\end{equation}
Since $\det S_i=-t$, we can write $\det V=(-t)^{b_p}$ where $b_p=\Big\lfloor\frac{p-1}{2}\Big\rfloor$. Hence, the characteristic polynomial simplifies to
\begin{equation}\label{eq:chi-Z}
\chi_p(\lambda)=\det{(\lambda I_n-UV^{-1})}=\det{(\lambda V-U)}\det{V^{-1}}=\frac{\det{Z_p}}{(-t)^{b_p}}.
\end{equation}
The matrix $Z_p(\lambda)=\lambda V-U$ in~\eqref{eq:chi-Z} turns out to be a pencil, tri-diagonal in nature, whose nonzero diagonal elements $a_i=(Z_p)_{ii}$, upper diagonal elements $b_i=(Z_p)_{i,i+1}$ and lower diagonal elements $c_i=(Z_p)_{i,i-1}$ are as follows:
\begin{equation}\label{eq:Z-entries}
(a_i,b_i,c_i)=\begin{cases}(\lambda+t,\,-1,\,-t),&i\ \text{odd},\\(-1-\lambda t,\,\lambda,\,\lambda t),&i\ \text{even}~.\end{cases}
\end{equation}
Hence, we can concisely write $Z_p(\lambda)$ as:
\begin{equation}\label{eq:Z-matrix}
Z_p(\lambda)=\begin{pmatrix}\lambda+t&-1&&&&\\\lambda t&-1-\lambda t&\lambda&&&\\&-t&\lambda+t&-1&&\\&&\lambda t&-1-\lambda t&\ddots&\\&&&\ddots&\ddots&b_{n-1}\\&&&&c_n&a_n\end{pmatrix}.
\end{equation}
For clarity, we present the explicit form of $U,V$ generating tri-diagonal $Z_5$:
{\small
\begin{equation}\label{eq:Z5-example}
U=\begin{pmatrix}-t&1&0&0\\0&1&0&0\\0&t&-t&1\\0&0&0&1\end{pmatrix}~;~V=\begin{pmatrix}1&0&0&0\\t&-t&1&0\\0&0&1&0\\0&0&t&-t\end{pmatrix}~;~Z_5(\lambda)=\begin{pmatrix}\lambda+t&-1&0&0\\\lambda t&-1-\lambda t&\lambda&0\\0&-t&\lambda+t&-1\\0&0&\lambda t&-1-\lambda t\end{pmatrix}~.
\end{equation}}
Since $\det V=t^2$, the characteristic polynomial for $p=5$ is given by
\begin{equation}\label{eq:chi5}
\chi_5(\lambda)=\frac{\det Z_5(\lambda)}{t^2}=\lambda^4+(2t+2t^{-1}-3)\lambda^3+(t^2+t^{-2}-3t-3t^{-1}+5)\lambda^2+(2t+2t^{-1}-3)\lambda+1.
\end{equation}
In the following subsection, we reformulate the expression of $\chi_p(\lambda)$ in terms of Chebyshev polynomials. This will enable us to obtain a simpler closed form expression for the $\det(I-M_p^q)$ which is required to determine the Alexander polynomial for these weaving links.
\bigskip
\paragraph*{\textbf{Characteristic polynomial of the weaving matrix}} We will start relating the determinants of the upper left $r\times r$ sub-blocks ($D_r$) of the tri-diagonal matrix $Z_p(\lambda)$ to write the expression of $\chi_p(\lambda)$ in terms of Chebyshev polynomials. Clearly, $\det Z_p=D_{p-1}$ and we assume $D_0=1$. Introducing the following variables
\begin{equation}\label{eq:alpha-gamma}
\alpha=\lambda+t,\qquad\delta=-(1+\lambda t),\qquad\tau=-\lambda t,
\end{equation}
the determinants of the sub-blocks are recursively related and extended by
\begin{equation}\label{eq:continuant}
D_1=\alpha,\qquad D_r=\begin{cases}\alpha D_{r-1}-\tau D_{r-2},&r\geq2\ \text{odd},\\\delta D_{r-1}-\tau D_{r-2},&r\geq2\ \text{even}.\end{cases}
\end{equation}
Such a recursion relation can be made to resemble the recursion of the Chebyshev polynomials in an adjoined variable $x=\sqrt{\alpha\delta/\tau}$ by the following redefinition
\begin{equation}\label{eq:DPQ}
D_{2r}=\tau^r\,E_{2r}(x)~;~D_{2r+1}=\alpha\,\tau^r\,\frac{E_{2r+1}(x)}{x}\qquad(r\geq0)~,
\end{equation}
with $E_0(x)=1$ and $E_1(x)=x$. Further, using~\eqref{eq:continuant} and $\alpha\delta=\tau x^2$, we get
\begin{align}
E_{2r+2}&=\frac{\delta D_{2r+1}-\tau D_{2r}}{\tau^{r+1}}=\frac{\alpha\delta}{\tau x}\,E_{2r+1}-E_{2r}=xE_{2r+1}-E_{2r},\\E_{2r+3}&=\frac{x\big(\alpha D_{2r+2}-\tau D_{2r+1}\big)}{\alpha\,\tau^{r+1}}=xE_{2r+2}-E_{2r+1},
\end{align}
satisfying the recursion $E_r(x)=xE_{r-1}(x)-E_{r-2}(x)$ for every $r\geq2$. These are the Chebyshev polynomials of the second kind, $E_r(x)=U_r(x/2)$~\cite{MH03} whose roots are $2\cos(\pi j/(r+1))$, $1\leq j\leq r$. Hence, we can write
\begin{equation}\label{eq:chain}
E_r(x)=\prod_{j=1}^{r}\Big(x-2\cos\frac{\pi j}{r+1}\Big),
\end{equation}
leading to a factorisation form for $E_{p-1}$ and for $\chi_p\propto D_{p-1}=\det Z_p$ over $\C(t)$. Note that for $r=p-1$, the roots satisfy $\cos\frac{\pi(p-j)}{p}=-\cos\frac{\pi j}{p},$ implying the product has to simplify as
\begin{equation}
\Big(x-2\cos\frac{\pi j}{p}\Big)\Big(x-2\cos\frac{\pi(p-j)}{p}\Big)=x^2-4\cos^2\frac{\pi j}{p}.
\end{equation}
For odd $p$, all the $p-1$ roots can be paired in this way. For even $p$, the root corresponding to $j=p/2$ is zero and remains unpaired, contributing an additional factor of $x$.

Using $b_p=\lfloor(p-1)/2\rfloor$, which denotes the number of such pairs, and another parameter $\varepsilon_p=p-1-2b_p$, which is $0$ for odd $p$ and $1$ for even $p$, the form~\eqref{eq:chain} for $r=p-1$ will be
\begin{equation}\label{eq:chain-p}
E_{p-1}(x)=x^{\varepsilon_p}\prod_{j=1}^{b_p}\Big(x^2-4\cos^2\frac{\pi j}{p}\Big).
\end{equation}
Such a factorisation is crucial to evaluate the tri-diagonal determinant $\det Z_p=D_{p-1}$. Using~\eqref{eq:alpha-gamma},~\eqref{eq:DPQ} and~\eqref{eq:chain-p}, we can simplify the $\det Z_p$ as
\begin{equation}\label{eq:det_Z}
\det Z_p=(-t)^{b_p}(\lambda+t)^{\varepsilon_p}\prod_{j=1}^{b_p}\Big[\lambda^2-\Big(4\cos^2\frac{\pi j}{p}-t-t^{-1}\Big)\lambda+1\Big].
\end{equation}
With these simplifications, we can put forth the following proposition for the characteristic polynomial~\eqref{eq:chi-Z} for the weaving matrix.
\begin{proposition}\label{prop:charpoly}
For $p\geq2$, the characteristic polynomial of the weaving matrix $M_p$ is
\begin{equation}\label{eq:charpoly}
\chi_p(\lambda)=(\lambda+t)^{\varepsilon_p}\prod_{j=1}^{b_p}\Big[\lambda^2-\Big(4\cos^2\frac{\pi j}{p}-t-t^{-1}\Big)\lambda+1\Big],
\end{equation}
where $b_p=\lfloor(p-1)/2\rfloor$ and $\varepsilon_p=p-1-2b_p$~.
\end{proposition}
Our goal is to determine the Alexander polynomial for any weaving link $\W(p,q)$ using the proposition. Essentially, we have to evaluate $\det(I_n-M_p^{\,q})$ in~\eqref{eq:closure}.

We introduce a root of unity $\zeta=e^{2\pi i/q}$ which helps in simplifying any square matrix $X$ as follows:
\begin{equation}\label{eq:prod_q}
I_n-X^q=\prod_{k=0}^{q-1}(I_n-\zeta^kX)~.
\end{equation}
In our context $X=M_p$. The characteristic polynomial gives, for the determinant of each of the terms involving powers $\zeta^k$,
\begin{equation}
\det(I_n-\zeta^kM_p)=\det\bigl(\zeta^k(\zeta^{-k}I_n-M_p)\bigr)=(\zeta^k)^n\chi_p(\zeta^{-k}).
\end{equation}
Using Proposition~\ref{prop:charpoly} together with $n=2b_p+\varepsilon_p$ gives
\begin{equation}
\det(I_n-\zeta^kM_p)=(1+t\zeta^k)^{\varepsilon_p}\prod_{j=1}^{b_p}\Bigg[1-\Big(4\cos^2\frac{\pi j}{p}-t-t^{-1}\Big)\zeta^k+\zeta^{2k}\Bigg].
\end{equation}
Incorporating $\zeta^k+\zeta^{-k}=2\cos(2\pi k/q)$ and the following parameter
\begin{equation}\label{eq:beta}
\beta_{jk}=4\cos^2\frac{\pi j}{p}-2\cos\frac{2\pi k}{q},\qquad1\leq j\leq b_p,\quad0\leq k\leq q-1,
\end{equation}
we can write
\begin{equation}
1-\Big(4\cos^2\frac{\pi j}{p}-t-t^{-1}\Big)\zeta^k+\zeta^{2k}=\zeta^k\Big(t+t^{-1}+2\cos\frac{2\pi k}{q}-4\cos^2\frac{\pi j}{p}\Big)=\frac{\zeta^k}{t}\big(t^2-\beta_{jk}t+1\big).
\end{equation}
Hence
\begin{equation}\label{eq:factor-general}
\det(I_n-\zeta^kM_p)=(1+t\zeta^k)^{\varepsilon_p}\prod_{j=1}^{b_p}\frac{\zeta^k}{t}\big(t^2-\beta_{jk}t+1\big).
\end{equation}
Substituting~\eqref{eq:factor-general} in $\det$ of~\eqref{eq:prod_q}, we obtain
\begin{equation}
\det(I_n-M_p^{\,q})=\left[\prod_{k=0}^{q-1}(1+t\zeta^k)\right]^{\varepsilon_p}\left[\prod_{k=0}^{q-1}\zeta^k\right]^{b_p}t^{-b_pq}\prod_{j=1}^{b_p}\prod_{k=0}^{q-1}\big(t^2-\beta_{jk}t+1\big).
\end{equation}
Using $\prod_{k=0}^{q-1}\zeta^k=\zeta^{q(q-1)/2}=(-1)^{q-1},$ and $\prod_{k=0}^{q-1}(1+t\zeta^k)=1-(-t)^q~,$ the above equation can be further simplified as
\begin{equation}\label{eq:power}
\det(I_n-M_p^{\,q})=(-1)^{b_p(q-1)}t^{-b_pq}\big(1-(-t)^q\big)^{\varepsilon_p}\prod_{j=1}^{b_p}\prod_{k=0}^{q-1}\big(t^2-\beta_{jk}t+1\big).
\end{equation}
The $k=0$ term in the product can be brought to a neat form introducing a $p$-th root of unity $\omega=e^{2\pi i/p}$ which simplifies~\eqref{eq:beta}
\begin{equation}
\beta_{j0}=4\cos^2\frac{\pi j}{p}-2=2\cos\frac{2\pi j}{p}=\omega^j+\omega^{-j}~,
\end{equation}
implying $t^2-\beta_{j0}t+1=(t-\omega^j)(t-\omega^{-j}).$ We can include the following relations
\begin{equation}\label{eq:zero-mode}
\frac{1-t^p}{1-t}=\prod_{\ell=1}^{p-1}(t-\omega^\ell)=(1+t)^{\varepsilon_p}\prod_{j=1}^{b_p}\big(t^2-\beta_{j0}t+1\big).
\end{equation}
and replace $1-(-t)^q=(1+t)\Omega_q(t)$~\eqref{eq:Omega} to simplify~\eqref{eq:power} to the following form:
\begin{equation}\label{eq:power-final}
\det(I_n-M_p^{\,q})=(-1)^{b_p(q-1)}t^{-b_pq}\frac{1-t^p}{1-t}\Omega_q(t)^{\varepsilon_p}\prod_{j=1}^{b_p}\prod_{k=1}^{q-1}\big(t^2-\beta_{jk}t+1\big).
\end{equation}
The form of $\det(I_n-M_p^{\,q})$ in~\eqref{eq:power-final} together with~\eqref{eq:burau-closure} leads us to the following theorem.
\begin{maintheorem}[Alexander polynomial for weaving links]\label{thm:A}
Let $p,q+1\geq2$, and define $b_p=\lfloor(p-1)/2\rfloor$, $\varepsilon_p=p-1-2b_p$, and $\Omega_q(t)=(1-(-t)^q)/(1+t)$. Then the Alexander polynomial for the weaving link $\W(p,q)$ is
\begin{equation}\label{eq:thmA}
\Delta_{\W(p,q)}(t)\doteq\Phi_{p,q}(t):=\Omega_q(t)^{\varepsilon_p}\prod_{j=1}^{b_p}\prod_{k=1}^{q-1}\Big[t^2-\Big(4\cos^2\frac{\pi j}{p}-2\cos\frac{2\pi k}{q}\Big)t+1\Big].
\end{equation}
The polynomial $\Phi_{p,q}(t)$ has integer coefficients, and degree $(p-1)(q-1)$.
\end{maintheorem}
Theorem~\ref{thm:A}~\eqref{eq:thmA} enables us to compute the roots of $\Delta_{\W(p,q)}(t)$ for any value of $p$ and $q$, and leads to the following corollary.
\begin{corollary}\label{cor:roots}
Every root $t$ of $\Phi_{p,q}(t)$ either lies on the unit circle with $\operatorname{Re}t>-1$ (Hoste condition), or satisfies
\begin{equation}\label{eq:root-interval}
3-2\sqrt2<t<3+2\sqrt2.
\end{equation}
\end{corollary}
\begin{proof}
We now determine the roots of $\Phi_{p,q}(t)$. From~\eqref{eq:beta}, we have that the bound on $\beta_{jk}$ is $-2<\beta_{jk}<6$. The roots of each quadratic factor $t^2-\beta_{jk}t+1$ are
\begin{equation}\label{eq:quadratic-roots}
t_{\pm}=\frac{\beta_{jk}\pm\sqrt{\beta_{jk}^2-4}}{2},\qquad t_+t_-=1.
\end{equation}
Depending on the value of $\beta_{jk}$, we have the following cases:
\begin{itemize}
\item For $-2<\beta_{jk}<2$, the roots are complex conjugates. Since their product is $1$, they lie on the unit circle, with $\operatorname{Re}t_{\pm}=\beta_{jk}/2>-1$.
\item For $\beta_{jk}=2$, both roots are equal to $1$.
\item For $2<\beta_{jk}<6$, the roots are positive and reciprocal. Using~\eqref{eq:quadratic-roots}, we obtain $3-2\sqrt2<t_-<1<t_+<3+2\sqrt2$.
\end{itemize}
Besides these roots for any $p$, we will also have the roots $-e^{2\pi ik/q}$ ($1\leq k\leq q-1$) on the unit circle due to the additional factor $\Omega_q(t)$ only when $p$ is even. Hence the roots satisfy the bounds for any $p$.
\end{proof}
We emphasise that the above theorem and corollary for the weaving link family include $\W(2,q)\equiv T(2,q)$ and $\W(3,2)\equiv4_1$ whose Alexander polynomials and roots were presented in the introduction to $\rho$ (Section~\ref{sec:prelim}).

So far, we have used the closed form in~\eqref{eq:thmA} to obtain the bound on the roots of the Alexander polynomial. The same closed form also enables us to determine its coefficients, and we use it in the following section to prove Fox's trapezoidal conjecture for all weaving links.
\bigskip
\section{Fox's trapezoidal conjecture}\label{sec:fox}

With the change of variable $t=-y$, the Alexander polynomial of the weaving link $W(p,q)$ takes the form
\begin{equation}\label{eq:fox-Psi}
\Psi_{p,q}(y):=\Phi_{p,q}(-y)=\Omega_q(-y)^{\varepsilon_p}\prod_{j=1}^{b_p}F_q\left(4\cos^2\frac{\pi j}{p},y\right)=\sum_{r=0}^{d}\alpha_ry^r,
\end{equation}
where $d=(p-1)(q-1)$, $b_p=\lfloor(p-1)/2\rfloor$, $\varepsilon_p=p-1-2b_p$, and $\Omega_q(-y)=1+y+\cdots+y^{q-1}$. Here
\begin{equation}\label{eq:fox-block}
F_q(c_j,y)=\prod_{k=1}^{q-1}\left[1+\left(c_j-2\cos\frac{2\pi k}{q}\right)y+y^2\right]=\sum_{r=0}^{2q-2}f_{q,r}(c_j)y^r,
\end{equation}
with $c_j=4\cos^2(\pi j/p)>0$ in~\eqref{eq:fox-Psi}. Coefficients with indices outside the range from zero to the degree of the corresponding polynomial are set to zero.

Note that each quadratic factor in~\eqref{eq:fox-block} has a coefficient sequence symmetric under reversal, namely $(1,c_j-2\cos(2\pi k/q),1)$. Further, a product of polynomials with symmetric coefficient sequences again has a symmetric coefficient sequence~\cite{And75,Sta89}. Hence $F_q(c_j,y)$ has degree $2q-2$ and a symmetric coefficient sequence, that is,
\begin{equation}\label{eq:f_q symmetry}
f_{q,r}(c_j)=f_{q,2q-2-r}(c_j).
\end{equation}
The factors indexed by $k$ and $q-k$ in~\eqref{eq:fox-block} are equal, since $\cos(2\pi k/q)=\cos(2\pi(q-k)/q)$. They can therefore be paired. When $q$ is even, there will be an additional factor for $k=\frac{q}{2}$. Consequently,
\begin{equation}\label{eq:fox-pairing}
F_q(c_j,y)=\begin{cases}P(y)^2,&q\text{ odd},\\[2mm][c_jy+(1+y)^2]P(y)^2,&q\text{ even},\end{cases}
\end{equation}
where
\begin{equation}\label{eq:fox-P}
P(y)=\prod_{1\leq k<q/2}\left(1+\left(c_j-2\cos\frac{2\pi k}{q}\right)y+y^2\right)=\sum_{i=0}^{q-1}p_iy^i.
\end{equation}
We will utilise the properties~\eqref{eq:fox-Psi}-\eqref{eq:fox-P} to prove the following theorem:
\begin{maintheorem}\label{thm:C}
For weaving links $W(p,q)$ with $p\geq3$ and $q\geq2$, the absolute values of the coefficients of the Alexander polynomial $\Psi_{p,q}(y)=\sum\limits_{r=0}^{d}\alpha_ry^r$~\eqref{eq:fox-Psi} satisfy Fox's trapezoidal conjecture
\begin{equation}\label{eq:sequence}
0<\alpha_0<\alpha_1<\cdots<\alpha_{\lfloor d/2\rfloor},\quad\alpha_r=\alpha_{d-r}.
\end{equation}
\end{maintheorem}

\noindent\textit{Proof.} We prove it in two steps:

\begin{itemize}
\item[(i)] We show that every factor $F_q(c_j,y)$ in~\eqref{eq:fox-block} satisfies
\begin{equation}\label{eq:fox-block-increase}
0<f_{q,0}(c_j)<f_{q,1}(c_j)<\cdots<f_{q,q-1}(c_j).
\end{equation}
\item[(ii)] We then prove that the product in~\eqref{eq:fox-Psi} continues to satisfy the strict inequalities and symmetry in~\eqref{eq:sequence}.
\end{itemize}
\bigskip
{\bf Proof for step (i)}

\bigskip
To study the coefficients of $F_q(c_j,y)$, we use its relation to the Chebyshev polynomials $T_q(w_j)$ of the first kind~\cite[18.5.1, 18.12.8]{DLMF18} satisfying
\begin{equation}
T_q(w_j)-1=2^{q-1}\prod_{k=0}^{q-1}\left(w_j-\cos\frac{2\pi k}{q}\right).
\end{equation}
Factor $(u^q-1)^2$, $2w_j=u+1/u$. Putting $w_j=(1+c_jy+y^2)/(2y)$ gives
\begin{equation}\label{eq:Fm}
F_q(c_j,y)=\frac{2y^q}{1+(c_j-2)y+y^2}\bigl(T_q(w_j)-1\bigr),\qquad q=m\geq1,
\end{equation}
where $F_1(c_j,y)=1$. We would like to obtain the generating function $\sum_{m\geq1}F_m(c_j,y)x^{m-1}$. Using the standard identity
\begin{equation}
\sum_{m\geq0}T_m(w_j)s^m=\frac{1-w_js}{1-2w_js+s^2}
\end{equation}
and subtracting the geometric series $\sum_{m\geq0}s^m=(1-s)^{-1}$, we obtain
\begin{equation}\label{eq:Tm-shift}
\sum_{m\geq1}\bigl(T_m(w_j)-1\bigr)s^m=\frac{s(w_j-1)(1+s)}{(1-s)(1-2w_js+s^2)}.
\end{equation}
Substituting $s=yx$ and using $2y(w_j-1)=1+(c_j-2)y+y^2$, we get
\begin{equation}\label{eq:fox-gf}
\begin{aligned}\sum_{m\geq1}F_m(c_j,y)x^{m-1}&=\frac{2}{\bigl(1+(c_j-2)y+y^2\bigr)x}\sum_{m\geq1}\bigl(T_m(w_j)-1\bigr)(yx)^m\\&=\frac{1+yx}{(1-yx)\bigl(1-(1+c_jy+y^2)x+y^2x^2\bigr)}.\end{aligned}
\end{equation}
Substituting $F_m(c_j,y)$~\eqref{eq:fox-block} and replacing $y=X/x$ in the above equation, we get over $\R((x))[[X]]$
\begin{equation}\label{eq:fox-substitution}
\sum_{q\geq1}\sum_{r=0}^{2q-2}f_{q,r}(c_j)X^rx^{q-1-r}=\frac{1+X}{1-X}D^{-1},\qquad D=1-x-c_jX+X^2-\frac{X^2}{x}.
\end{equation}
To extract the coefficients of $x$, note that
\begin{equation}
-Dx=x^2-(1-c_jX+X^2)x+X^2=(x-x_+)(x-x_-),
\end{equation}
where
\begin{equation}
x_\pm=\frac{1-c_jX+X^2\pm\sqrt{(1-c_jX+X^2)^2-4X^2}}{2}.
\end{equation}
Introducing the power series $C=C(c_j,X)$ (see~\eqref{eq:app-C} and~\eqref{eq:app-C-rec} of Appendix~\ref{app:C-positive}) ($x_+(0)=1$), we obtain $x_-=X^2C$, where $C(c_j,0)=1$. Also, since $x_+x_-=X^2$, it follows that $x_+=C^{-1}$ and
\begin{equation}
D=C^{-1}(1-xC)\left(1-\frac{X^2C}{x}\right).
\end{equation}
The coefficient of $x^n$ in $1/D$ by the above equation is
\begin{equation}\label{eq:fox-D-coeff}
[x^n]D^{-1}=\frac{C^{n+1}}{1-X^2C^2},\qquad n\geq0.
\end{equation}
We are interested in the successive differences of the coefficients of $F_q(c_j,y)$~\eqref{eq:fox-block} to prove the inequality~\eqref{eq:fox-block-increase}:
\begin{equation}\label{eq:delta}
\delta_{q,r}(c_j)=f_{q,r}(c_j)-f_{q,r-1}(c_j).
\end{equation}
In fact, multiplying~\eqref{eq:fox-block} with $1-y$ and the symmetry property~\eqref{eq:f_q symmetry} leads to a series for $\delta_{q,r}(c_j)$ as follows
\begin{equation}\label{eq:fox-delta-exp}
(1-y)F_q(c_j,y)=\sum_{r=0}^{2q-1}\delta_{q,r}(c_j)y^r=\sum_{r=0}^{q-1}\delta_{q,r}(c_j)\bigl(y^r-y^{2q-1-r}\bigr).
\end{equation}
Note that the generating function of the above equation with a change of variable $y=X/x$ is equivalent to~\eqref{eq:fox-substitution} multiplied by $1-X/x$. Comparing the coefficients of $x^n$ from both sides, it simplifies to
\begin{equation}\label{eq:fox-difference}
\sum_{r\geq0}\delta_{n+r+1,r}(c_j)X^r=\frac{1+X}{1-X}[x^n]\left[\left(1-\frac{X}{x}\right)D^{-1}\right]=C^n\frac{(1+X)C}{(1-X)(1+XC)},\quad n\geq0.
\end{equation}
Using~\eqref{eq:fox-delta-exp} and the symmetry of the coefficients of $F_q(c_j,y)$~\eqref{eq:f_q symmetry}, we can convert the inequalities in~\eqref{eq:fox-block-increase} to
\begin{equation}\label{eq:delta_get_0}
\delta_{q,r}(c_j)>0,\qquad0\le r\le q-1.
\end{equation}
We start with substituting $n=0$ in~\eqref{eq:fox-difference}, which reduces to
\begin{equation}\label{eq:delta_l}
\sum_{\ell\geq0}\delta_{\ell+1,\ell}(c_j)X^\ell=\frac{(1+X)C}{(1-X)(1+XC)}.
\end{equation}
Further, putting $n=q-1-r$ in~\eqref{eq:fox-difference} and using~\eqref{eq:delta_l}, the coefficient of $X^r$ is obtained by multiplying the coefficient of $X^\ell$ in~\eqref{eq:delta_l} with the coefficient of $X^{r-\ell}$ in $C^{n}$, and summing over $\ell$. Therefore, we obtain,
\begin{equation}\label{eq:fox-coeff-reduction}
\delta_{q,r}(c_j)=\sum_{\ell=0}^{r}\delta_{\ell+1,\ell}(c_j)[X^{r-\ell}]C^{q-1-r},\qquad0\leq r\leq q-1.
\end{equation}
This expression will give the required ingredients to prove~\eqref{eq:delta_get_0} once we establish that the coefficients of $C$ are nonnegative and that $\delta_{\ell+1,\ell}(c_j)>0$. The positivity of the coefficients of $C$ can be proved by using $x_++x_-=1-c_jX+X^2$ and the defining relation for $C$, which is, by $Cx_+=1$,
\begin{equation}\label{eq:fox-C-positive}
C(c_j,X)=1+c_jXC+X^2C(C-1),\qquad C(c_j,0)=1.
\end{equation}
As $c_j\geq0$, the coefficients of $C(c_j,X)$ have been shown to be nonnegative (see Appendix~\ref{app:C-positive}). The same is therefore true of every nonnegative integer power of $C$.

Next, we evaluate $\delta_{q,q-1}(c_j)$, using~\eqref{eq:fox-pairing} which will allow us to prove $\delta_{\ell+1,\ell}(c_j)>0$. Since each quadratic factor in $P(y)$ has symmetric coefficients, we have $p_i=p_{n-i}$ ($n=\deg P$). With the convention that $p_i=0$ whenever $i$ lies outside the range $0\leq i\leq n$, we obtain
\begin{equation}\label{eq:fox-square}
[y^n]P(y)^2-[y^{n-1}]P(y)^2=\sum_{i\in\mathbb Z}p_i^2-\sum_{i\in\mathbb Z}p_ip_{i+1}=\frac12\sum_{i\in\mathbb Z}(p_i-p_{i+1})^2>0.
\end{equation}
For any odd integer $q>0$, the value of $F_q(c_j,y)=P(y)^2$ in~\eqref{eq:fox-pairing} together with the above equation gives
\begin{equation}\label{eq:middle-odd}
\delta_{q,q-1}(c_j)=[y^{q-1}]\,P(y)^2-[y^{q-2}]\,P(y)^2=\frac12\sum_{i\in\mathbb Z}\bigl(p_i-p_{i+1}\bigr)^2>0.
\end{equation}
Note that the additional factor in~\eqref{eq:fox-pairing} for any even value $q>0$ will still lead to the positive condition $\delta_{q,q-1}(c_j)>0$ via $(1+y)P,P$. We can hence claim that
\begin{equation}
\delta_{\ell+1,\ell}(c_j)>0\quad\text{for all}\quad\ell\ge0.
\end{equation}
Clearly, imposing the above condition in~\eqref{eq:fox-coeff-reduction} with the $C(c_j,X)$ series with positive coefficients~\eqref{eq:app-C} and~\eqref{eq:app-C-rec} proves the positivity criterion:
\begin{equation}
\delta_{q,r}(c_j)=f_{q,r}(c_j)-f_{q,r-1}(c_j)>0~{\rm for}~0\le r\le q-1~{\rm and~any~}c_j~.\square\label{eq:positvity}
\end{equation}
Having proved step (i), we will prove step (ii) involving products $\prod_{m}F_q(c_m,y)$.

\bigskip
{\bf Proof for step (ii)}

\bigskip
We start with the following recursive product ($d_s=2s(q-1)$):
\begin{equation}\label{eq:fox-partial-products}
\xi_{s+1}(y)=F_q(c_{s+1},y)\xi_s(y)\ (s<b_p),\ \text{where}\ \xi_s(y)=\prod_{j=1}^{s}F_q(c_j,y)=\sum_{i=0}^{d_s}\alpha_i^{(s)}y^i,\,1\leq s\leq b_p.
\end{equation}
Recall the {\bf proof of step (i)} where we proved that the coefficients of $F_q(c_{j},y)$ follow~\eqref{eq:positvity}. In fact $\xi_s(y)\vert_{s=1}=F_q(c_1,y)$. Hence the coefficients $\alpha_i^{(s)}$ for $s=1$ indeed satisfy
\begin{equation}\label{eq:fox-base}
[\alpha_0^{(s=1)}={f_{q,0}}]<[\alpha_1^{(s=1)}=f_{q,1}]<\cdots<[\alpha_{d_{s}/2}^{(s=1)}=f_{q,d_1/2}].
\end{equation}
Assuming the above inequality is satisfied for any $s<b_p$,
\begin{equation}\label{eq:fox-induction}
1=\alpha_0^{(s)}<\alpha_1^{(s)}<\cdots<\alpha_{d_s/2}^{(s)},
\end{equation}
we check through mathematical induction for the recursive product. Multiplying both sides of~\eqref{eq:fox-partial-products} by $1-y$, we obtain
\begin{equation}\label{eq:Psi_s+1}
(1-y)\xi_{s+1}(y)=\sum_{r=0}^{q-1}\delta_{q,r}(c_{s+1})\bigl(y^r-y^{2q-1-r}\bigr)\sum_{i=0}^{d_s}\alpha_i^{(s)}y^i,
\end{equation}
where we have used~\eqref{eq:fox-delta-exp}. Comparing the coefficients of the same power of $y^i$ on both sides of the above equation, we get
\begin{equation}\label{eq:fox-geometric}
\alpha_i^{(s+1)}-\alpha_{i-1}^{(s+1)}=\sum_{r=0}^{q-1}\delta_{q,r}(c_{s+1})\left(\alpha_{i-r}^{(s)}-\alpha_{i+r+1-2q}^{(s)}\right),\ i\in\Z.
\end{equation}
Clearly, the LHS is positive for $s=1$ to $b_p-1$, $0\le2i\le d_{s+1}$ as the RHS is positive by symmetry ($i+r+1-2q<\min(i-r,d_s-i+r)$, terms $\ge0$, first $>0$). Hence, we can recursively infer that the difference in the successive coefficients of $\Psi_s(y):=\xi_s$ indeed obeys
\begin{equation}\label{eq:alpha_i_s}
\alpha_i^{(s)}-\alpha_{i-1}^{(s)}>0~\forall~0<s\leq b_p~{\rm and}~0<i+1<2+d_s/2~.
\end{equation}
For any odd $p$, we have $\varepsilon_p=0$ and hence $\Psi_{p,q}=\xi_{b_p}$ satisfies the trapezoidal conjecture. Note that, we have an additional factor $\Omega_q(-y)^{\varepsilon_p}$ for even $p$ ($s=b_p$). In fact, we can write
\begin{equation}\label{eq:psi_final}
(1-y)\Psi_{p,q}=(1-y^q)\xi_{b_p}=(1-y^q)\sum_{i}\alpha^{(b_p)}_iy^i.
\end{equation}
Comparing the coefficients of $y^i$ we get
\begin{equation}\label{eq:fox-omega-difference}
\alpha_i-\alpha_{i-1}=\alpha_i^{(b_p)}-\alpha_{i-q}^{(b_p)},\quad0<i\leq(d_s+q-1)/2.
\end{equation}
The RHS can be rewritten as ($0\le r<q$)
\begin{equation}
\alpha_i^{(b_p)}-\alpha_{i-q}^{(b_p)}=[\alpha_i^{(b_p)}-\alpha_{i-1}^{(b_p)}]+[\alpha_{i-1}^{(b_p)}-\alpha_{i-2}^{(b_p)}]+\cdots+[\alpha_{i-q+1}^{(b_p)}-\alpha_{i-q}^{(b_p)}].
\end{equation}
By symmetry keep $0\le i-r\le d_s-i$. Each of these terms in square brackets is positive by~\eqref{eq:alpha_i_s}, leading the sum to be positive. Hence, we infer, for $p$ even, the difference inequality, so the consecutive absolute coefficients of the Alexander polynomial obey the trapezoidal conjecture:
\begin{equation}
\alpha_i-\alpha_{i-1}>0~{\rm for}~0<i\leq(d_s+q-1)/2~.~\square
\end{equation}
$p=2$ or $q=1$ gives $d+1$ ones.

In the next section, we rewrite the Alexander polynomial of weaving links $\W(p,q)$ to obtain the Conway polynomial and use this to then prove Takemura's Conjecture~\ref{conj:takemura}.
\bigskip
\section{Conway polynomial and Takemura's conjecture}\label{sec:conway}
Let $q>1$ (else both $1$). Recall that the Alexander polynomial $\Delta^c_L(t)$ can be converted by a change of variable to the Conway polynomial $\nabla_L(z)$ where
\begin{equation}\label{eq:conway-subst}
z=t^{1/2}-t^{-1/2}\implies z^2+2=t+t^{-1}
\end{equation}
In Theorem~\ref{thm:A}, we determined $\Delta_{\W(p,q)}$ only up to an overall factor $\pm t^r$. However, to prove Takemura's Conjecture~\ref{conj:takemura} we have to include the exact factor and rewrite the Conway polynomial in terms of $z$. This is needed to investigate the relation under the $(p,q)\rightarrow(q,p)$ transformation for the weaving links $\W_{p,q}=\W(p,q)$. Using $\nu_j=2\cos(2\pi j/p)$ and $\kappa_k=2\cos(2\pi k/q)$ in~\eqref{eq:beta}, we get $\beta_{jk}=2+\nu_j-\kappa_k$. Further, dividing each quadratic factor of~\eqref{eq:thmA} by $t$, each factor will simplify to
\begin{equation}\label{eq:conway-quadratic}
t^{-1}\bigl(t^2-\beta_{jk}t+1\bigr)=\bigl(t+t^{-1}\bigr)-2-\nu_j+\kappa_k=z^2-\nu_j+\kappa_k
\end{equation}
where we have replaced $t+t^{-1}$ by $z^2+2$. We will use the explicit Alexander polynomial including the overall factor $\pm t^{r/2}$ for any link~\cite[Section~3.4.1, Theorem~3.13]{KT08} ($s=-t^{1/2}$) obtained from a $p$-strand braid instead of~\eqref{eq:burau-closure}. That is, for $\gamma\in B_p$ with exponent sum $e(\gamma)$,
\begin{equation}\label{eq:conway-burau}
\nabla_{\widehat\gamma}\bigl(t^{1/2}-t^{-1/2}\bigr)=(-1)^{p-1-e(\gamma)}\,t^{(p-1-e(\gamma))/2}\,\frac{1-t}{1-t^{p}}\,\det\bigl(I_{p-1}-\bar\rho(\gamma)\bigr).
\end{equation}
For the weaving link $\W(p,q)$, the exponent sum is $e(\gamma)=q\varepsilon_p,\gamma=A_p^q$ (see Theorem~\ref{thm:A}). Hence the above equation for the weaving link gives
\begin{equation}\label{eq:conway-product-t}
\nabla_{\W(p,q)}\bigl(t^{1/2}-t^{-1/2}\bigr)=(-1)^{b_p(q-1)}\Bigl[(-1)^{q-1}\,t^{-\frac{q-1}{2}}\,\Omega_q(t)\Bigr]^{\varepsilon_p}\prod_{j=1}^{b_p}\prod_{k=1}^{q-1}\bigl(t+t^{-1}-2-\nu_j+\kappa_k\bigr).
\end{equation}
The above expression is not in a form having symmetry when we interchange $p\leftrightarrow q$. So, we will square the above expression and use the $\nu_j=\nu_{p-j}$ symmetry to simplify for both odd $p$ and even $p$. Pair $k,q-k$ in $\Omega_q^2$. Such a square for any $p$ turns out to be
\begin{equation}\label{eq:conway-square-t}
\begin{aligned}\big[\nabla_{\W(p,q)}(z)|_{z=\bigl(t^{1/2}-t^{-1/2}\bigr)}\big]^2&=\prod_{j=1}^{p-1}\prod_{k=1}^{q-1}\bigl(t+t^{-1}-2-\nu_j+\kappa_k\bigr)\\&=\prod_{j=1}^{p-1}\prod_{k=1}^{q-1}\bigl(z^2-\nu_j+\kappa_k\bigr).\end{aligned}
\end{equation}
Observe that interchanging $p$ and $q$ interchanges $\nu_j\leftrightarrow\kappa_k$ leading to factors $(z^2-\kappa_k+\nu_j)$, each of which is equal to $-\bigl((iz)^2-\nu_j+\kappa_k\bigr)$. That is, $z\rightarrow iz$, the product multiplied by $(-1)$ for each factor. Hence, the squares of the Conway polynomials for the weaving links are related as
\begin{equation}\label{eq:conway-squares}
\nabla_{\W(q,p)}(z)^2=(-1)^d\,\nabla_{\W(p,q)}(iz)^2=\Bigl(i^{\varepsilon_p\varepsilon_q}\,\nabla_{\W(p,q)}(iz)\Bigr)^2.
\end{equation}
Taking square roots of both sides can lead to two possibilities. However, comparing $[z^d]$ in the explicit Conway polynomials of both $\W(p,q)$ and $\W(q,p)$ via $i^{2b_{d+1}}=(-1)^{b_p(q-1)+b_q(p-1)}$ implies
\begin{equation}\label{eq:conway-duality}
\nabla_{\W(q,p)}(z)=i^{-\varepsilon_p\varepsilon_q}\,\nabla_{\W(p,q)}(iz).
\end{equation}
Finally, we write $\nabla_{\W(p,q)}(z)=\sum_ra_rz^r$ and $\nabla_{\W(q,p)}(z)=\sum_rb_rz^r$. Comparing the coefficients of $z^r$ on both sides of~\eqref{eq:conway-duality}, we obtain
\begin{equation}
b_r=i^{\,r-\varepsilon_p\varepsilon_q}a_r.
\end{equation}
Since $a_r$ and $b_r$ are integers, both must be zero when $r-\varepsilon_p\varepsilon_q$ is odd. For the remaining values of $r$, noting that $\varepsilon_p\varepsilon_q$ is either $0$ or $1$, we find that
\begin{equation}
b_r=\begin{cases}a_r,&r\equiv0,1\pmod{4},\\-a_r,&r\equiv2,3\pmod{4}.\end{cases}
\end{equation}
This proves Takemura's Conjecture~\ref{conj:takemura} for weaving link $W(p,q)$.
\bigskip
\begingroup
\renewcommand{\addcontentsline}[3]{}
\section*{Acknowledgements}
\endgroup
A.S. and P.S. are supported by OPUS grant no. 2022/47/B/ST2/03313 funded by the National Science Centre (NCN), Poland. 
\medskip
\par\medskip\noindent\emph{Note.}
After completing this paper we came across AI generated~\cite{Sta26} that contains some overlaps with this work.

\bigskip
\appendix
\section{Nonnegativity of the coefficients of \texorpdfstring{$C$}{C}}
\label{app:C-positive}

In this appendix, we show that $C=C(c_j,X)$~\eqref{eq:fox-C-positive} is a series in $X$ with nonnegative coefficients.
\begin{equation}\label{eq:app-C}
C(c_j,X)=\sum_{i=0}^{\infty}\gamma_i(c_j)X^i,\quad\text{with}\quad C(c_j,0)=1\implies\gamma_0=1~,
\end{equation}
where $\gamma_i(c_j)$ are functions of $c_j=4\cos^2(\pi j/p)\geq0$. Substituting the above series in~\eqref{eq:fox-C-positive}, we can recursively solve for $(\gamma_i)_{i>0}(c_j)$ by equating the same powers of $X$:

\begin{equation}
\begin{aligned}\gamma_1&=c_j\gamma_0=c_j,\quad\gamma_2=c_j\gamma_1=c_j^2,\quad\gamma_3=c_j\gamma_2+\gamma_0\gamma_1=c_j^3+c_j,\\\gamma_4&=c_j\gamma_3+\gamma_0\gamma_2+\gamma_1^2=c_j^4+3c_j^2,\quad\gamma_5=c_j\gamma_4+\gamma_0\gamma_3+\gamma_1\gamma_2+\gamma_2\gamma_1=c_j^5+6c_j^3+c_j.\end{aligned}
\end{equation}
This further leads to the following recurrence relation
\begin{equation}\label{eq:app-C-rec}
\gamma_n=c_j\gamma_{n-1}+\sum_{k=1}^{n-2}\gamma_{n-2-k}\gamma_k,\qquad n\geq1,
\end{equation}
where the sum is zero for $n=1$ and $n=2$. Since $\gamma_0=1$ and all the $\gamma_i$ are functions of $c_j\geq0$, $\gamma_i\ge c_j^i$ by induction. This automatically implies that all the coefficients of the series $C(c_j,X)$ are positive for $c_j>0$. This property we used in Section~\ref{sec:fox}.

\bigskip
\begingroup
\renewcommand{\addcontentsline}[3]{}
\section*{Tool use}
\endgroup

ChatGPT (OpenAI) was used during preliminary mathematical exploration. The mathematical arguments were extensively developed, reformulated, and verified by the authors, who take full responsibility for the final work.

\bibliographystyle{unsrt}
\raggedbottom
\bibliography{refs}
\end{document}